\documentclass[11pt,a4paper]{article}
\usepackage[T1]{fontenc}
\usepackage{lmodern}
\usepackage{amsmath,amssymb,amsthm,booktabs,microtype}
\usepackage[margin=28mm,top=27mm,bottom=29mm,headheight=14pt]{geometry}
\usepackage{fancyhdr,xcolor}
\definecolor{ink}{RGB}{19,61,87}
\usepackage[colorlinks=true,linkcolor=ink,urlcolor=ink,citecolor=ink,pdfauthor={Qi-Yang Zheng},pdftitle={Powerful neighbours and a divisor-count obstruction for consecutive integers}]{hyperref}
\newtheorem{theorem}{Theorem}[section]
\newtheorem{lemma}[theorem]{Lemma}
\newtheorem{proposition}[theorem]{Proposition}
\newtheorem{corollary}[theorem]{Corollary}
\theoremstyle{definition}\newtheorem{problem}[theorem]{Problem}
\newtheorem{inputthm}[theorem]{Spectral input}
\newcommand{\Q}{\mathbb Q}\newcommand{\Z}{\mathbb Z}
\newcommand{\PP}{\mathbb P}
\newcommand{\avg}{\operatorname{av}}

\newcommand{\dd}{\partial}

\newcommand{\dx}[2]{\href{https://dxdy.ru/topic148829#1.html}{#2}}
\newcommand{\oai}[2]{\href{https://github.com/openai/math/tree/main/preprints/#1-December-14-2026}{#2}}
\numberwithin{equation}{section}
\begin{document}
\thispagestyle{plain}
\begin{center}
{\LARGE\bfseries Powerful neighbours and a divisor-count\\[4pt] obstruction for consecutive integers\par}
\vspace{10pt}
{\large Qi-Yang Zheng}\par\vspace{4pt}
\end{center}
\begin{abstract}
Let $\tau$ be the divisor function. Using the single-interval spectral height inequality of OpenAI, we show that for every positive even $N$, at least one of $\tau(N)$ and $\tau(N+2)$ lies outside the two residue classes $\pm2$ modulo $12$. This gives the upper bound in a problem of Dziubenko and Letsko. We classify adjacent positive integers $x,y$ with $x>1$ powerful and every odd prime factor of $y$ occurring at least four times. The only ordered pairs are $(9,8)$ and $(239^2,2\cdot13^4)$. In particular, no two consecutive powerful integers have a $4$-full member. A degree-eight cover with four rational targets reduces the classification to finite ranges, verified by two integer algorithms. We also give elementary exclusions for infinite families of counts $2K$ with $\gcd_{p\mid K}(p-1)=2$ that do not use the height inequality.
\end{abstract}

\section{The question and the results}
Write $\tau(m)=\prod_{p^j\parallel m}(j+1)$, and let $M(k)$ denote the longest run of positive integers with exactly $k$ divisors each. The first question at the end of \cite[\S5]{DL} is the following.
\begin{problem}\label{prob}
Is $M(k)=3$ for every $k>2$ with $k\equiv\pm2\pmod {12}$?
\end{problem}
The two directions have different content. The lower bound requires a triple for each $k$. The upper bound follows from an obstruction involving just the two even positions.
\begin{theorem}\label{main}
For every positive even integer $N$, the numbers $\tau(N)$ and $\tau(N+2)$ cannot both belong to
$\{k>0:k\equiv 2\text{ or }10\pmod {12}\}$.
\end{theorem}
\begin{corollary}\label{cor}
For $K>1$ with $(K,6)=1$, one has $M(2K)\le3$. In particular, if four consecutive positive integers have a common divisor count $k>2$, then $3\mid k$ or $4\mid k$.
\end{corollary}
\begin{proof}
Two of the four integers are even and differ by two. An odd common divisor count would make every term a square, which is impossible. Every even $k$ divisible by neither $3$ nor $4$ belongs to one of the two classes in Theorem~\ref{main}.
\end{proof}

An integer is \emph{powerful} if every prime factor occurs at least twice. We include $1$. Our main Diophantine statement is as follows.
\begin{theorem}\label{adj}
Let $x,y$ be positive integers with $x>1$ powerful and $|x-y|=1$. Suppose every odd prime divisor of $y$ occurs with exponent at least four. Then
\[
 (x,y)\in\{(9,8),\ (57121,57122)\}=\{(3^2,2^3),\ (239^2,2\cdot13^4)\}.
\]
\end{theorem}
\begin{corollary}\label{neighbours}
In a pair of consecutive powerful positive integers, each member has a prime factor of exponent exactly two or three.
\end{corollary}
\begin{proof}
Neither listed value of $y$ is $4$-full. The pair containing $1$ also contains $2$, which is not powerful.
\end{proof}

\paragraph{Scope of the proof.}
Theorems~\ref{main} and~\ref{adj} and Corollaries~\ref{cor} and~\ref{neighbours} use exactly the spectral statement recorded as Input~\ref{sp} below, taken from the 14 December 2026 preprint \cite{SH}. We have checked its statement and normalization against the source. Its foundational proof has not been independently verified here. Its authors state the inequality without conjectural hypotheses. To make the dependence auditable, the general conclusions may equivalently be read as implications from Input~\ref{sp}. The argument uses neither the $abc$ conjecture nor a prime-pattern hypothesis. The companion Lean results described in \cite{scope} do not by themselves certify this input. In particular the formal interface for Beal uses its own stability hypothesis. Section~\ref{elem} gives separate unconditional results independent of that preprint. We make no claim to the lower bound in Problem~\ref{prob}.

\paragraph{Previous results.}
D\"untsch and Eggleton \cite[Thm.~6.2]{DE} gave $M(2p)\le3$ for primes $p>3$. Dziubenko and Letsko \cite[Lemmas 3--4 and Thm.~2]{DL} obtained $M(2K)\le5$ in the range of the question, $M(2pq)\le4$ for primes $p,q\ge5$, and $M(2pq)\le3$ when $\gcd(p-1,q-1)>4$. The maintained summary \cite{forum} reports the bound three for all $pq$, allowing $p=q$, and for products whose prime factors have $\gcd(p_i-1)>2$. The July 2022 English draft \cite{draft} treats $2pq$ by splitting the prime powers between the two even terms. Although its Theorem~1 is phrased for a pair, the last case on pp.~10--11 assumes a run of four to bound an odd neighbour. Thus that argument establishes a run obstruction in its last case. The four forms $x=t^2\pm1,2t^2\pm1$ used below also appear in the forum post of 2 July 2022. The distinction between the draft and the planned joint article is discussed in \cite{forum}. OEIS A119479 \cite{oeis} records values of $M$. None of the forum results is a premise here.

\paragraph{Method.}
The map $Y=4U^4(1-U^4)$ makes $1-Y$ a square, where $Y$ is a signed choice of $y$. Its ramification over $1$ absorbs the condition that $x$ is powerful. The four simple points above $0$ can all be moved to rational lines. Their mean contribution is at least $0.1359$ per unit of logarithmic size, exceeding the cost $1/8$. This adapts the use of fibres in \cite{Beal,Hotta} to a pair in which orders as small as two occur on one side and the prime two is exceptional on the other. The larger exception is the classical identity $239^2+1=2\cdot13^4$.

\section{Reduction to adjacent powerful integers}\label{reduction}
If $\tau(m)=2K$ with $(K,6)=1$, exactly one prime divisor of $m$ has odd exponent. That exponent equals $2b-1$ for $b\mid K$, hence is one or at least nine. Each positive even exponent $j$ satisfies $j+1\mid K$, so $j\ge4$ and $j\equiv0,4\pmod6$. In particular $m$ is a prime times a square, with the prime allowed to divide the square root.

\begin{proof}[Proof of Theorem~\ref{main} from Theorem~\ref{adj}]
Suppose the two divisor counts belong to the indicated classes. The term with $2$-adic order one must be twice an odd square, hence $2\bmod 8$. If it were $N$, then $v_2(N+2)=2$, forcing $3\mid\tau(N+2)$. Consequently
\begin{equation}\label{pair}
 N+2=2x^2,\qquad N=2(x-1)(x+1),\qquad e=v_2(N)\ge4,
\end{equation}
where $x>1$ is odd and powerful. Indeed, an exponent one in $x$ would give an exponent two in $N+2$. If $e$ were odd, then $N=2z^2$ and $x^2-z^2=1$, impossible for $z>0$. Thus $e$ is even.

Choose $\varepsilon\in\{1,-1\}$ by $v_2(x-\varepsilon)=1$ and write
\begin{equation}\label{AB}
 x-\varepsilon=2A,\qquad x+\varepsilon=2^{e-2}B,\qquad
 2^{e-3}B-A=\varepsilon.
\end{equation}
Here $A,B$ are odd and coprime. Since $N=2^e AB$, exactly one of $A,B$ is a square. Its square root is powerful, by the even exponent restriction. This includes a square equal to one. If $A$ is square, take $y=2A$. Otherwise take $y=2^{e-2}B$. The exponent $v_2(y)$ is one or even, excluding $y=8$. Theorem~\ref{adj} leaves only $x=57121=239^2$. Its two neighbours satisfy
\[
 \begin{aligned}
 x-1&=57120=2^5\cdot3\cdot5\cdot7\cdot17, &\tau(x-1)&=6\cdot2^4=96,\\
 x+1&=57122=2\cdot13^4, &\tau(x+1)&=2\cdot5=10.
 \end{aligned}
\]
For the original even pair $N,N+2$, substituting $x=57121$ in \eqref{pair} gives
\[
 \begin{aligned}
 N&=2(x-1)(x+1)=2^7\cdot3\cdot5\cdot7\cdot13^4\cdot17,
 &\tau(N)&=8\cdot2^4\cdot5=640,\\
 N+2&=2x^2=2\cdot239^4,
 &\tau(N+2)&=2\cdot5=10.
 \end{aligned}
\]
In particular, $e=v_2(N)=1+5+1=7$, contradicting the evenness of $e$.
\end{proof}

In general, if $\tau(N)=\tau(N+2)=2K$, then
\begin{equation}\label{budget}
 K=\tau(x^2),\qquad 2K=(e+1)\tau(A)\tau(B).
\end{equation}
Section~\ref{elem} uses these identities. The proof above does not require equal divisor counts.

\section{The height estimate used here}\label{height}
Let $E/\Q$ be a finite Galois extension. At $v\mid p$ set $v(p)=1$ and $v(0)=+\infty$. Put $n_v=[E_v:\Q_p]/[E:\Q]$. For a row $R=(R_1,R_2)$ use the Euclidean height
\[
 h([R])=\frac1{[E:\Q]}\sum_{\sigma:E\hookrightarrow\mathbb C}\log\|\sigma R\|_2
 -\sum_{p,v\mid p}n_v\min_i v(R_i)\log p .
\]
At each finite place $v$ choose a basis $\alpha,\beta$ of $\Z^2$ with $P=[\alpha+s\beta]$ and $v(s)\ge0$. The basis may vary with $v$. We use the first coefficient of \cite[\S2]{SH}. Fix an integral $t\in\overline{\Q}_p$. In Fontaine's ring $A_{\rm inf}=W(\mathcal O_{\mathbb C_p^\flat})$, let $\theta$ be the evaluation, $\langle t\rangle$ a multiplicative bracket made from compatible roots and $\xi=p-\langle p\rangle$. In $A_{\rm inf}[1/p]/(\xi^2)$ the algebraic lift of $t$ is $\langle t\rangle+\xi\dd t$, where a coefficient of $\xi$ is identified via $\theta$.

\begin{inputthm}[{\cite[Cor.~3.5]{SH}, with $T=3$}]\label{sp}
For $P\in\PP^1(E)\setminus\PP^1(\Q)$, choose, at each finite place, data
\[
 v(s)\ge c\ge0,\quad v(\dd s)\ge d,\quad d\le c,\quad w\ge0,\quad S=h([\alpha]).
\]
Take $c,d,w$ zero at almost all places. Put
\begin{equation}\label{gain}
 G(c,d,w,S)=\frac34\left(\int_1^3\min\{wz,d,2c-wz\}\frac{dz}{z^2}-Sw\right).
\end{equation}
Write $G_v=G(c_v,d_v,w_v,S_v)$ for the gain at $v$. Then
\begin{equation}\label{spectral}
 \sum_{p,v\mid p}n_vG_v\log p\le h(P)+\Phi,\qquad
 \Phi=\tfrac32\log3-\tfrac54\log2-\tfrac12(\gamma+\log(2\pi))<-0.426 .
\end{equation}
\end{inputthm}

Here $\gamma$ is Euler's constant. The source uses $v(\cdot)\log p$. Scale $c,d$ by $\log p$, bound the maximum below by the value at weight $w\log p$ and divide by two. The charge condition is $S\ge\max\{h([\alpha]),-\log3\}$, automatic for a primitive integral row. For $F(z)=z\log z$, $q=1/3$ and $l=1-q$, the constant on the right is
\[
 -\frac{\gamma+\log(2\pi)}2+
 \frac{-F(q)-F(l)+[F(2)-2F(1+q)+F(2q)]/2+2(1/2-q)\log2}{2l}.
\]
Only the prime power $2$ contributes. This gives \eqref{spectral} since $-F(q)-F(l)=\log3-(2/3)\log2$, the reflection term is $\log3-(4/3)\log2$ and the prime-power term is $(\log2)/3$. The plus sign applies to every nonrational point. Only the minus sign requires $P$ to be totally real. We use the metric $I_2$ and local bases in $\mathrm{GL}_2(\Z)$. The single-interval corollary imposes no separate stability hypothesis. The accompanying script \texttt{audit.py} bounds $\Phi$ by rational arithmetic, using $\gamma>\sum_{j=1}^n 1/j-\log n-1/n$ at $n=20000$, Machin's formula for $\pi$ and the series for $\operatorname{arctanh}$ for logarithms.

\paragraph{Local rules.}
As in \cite[Lemma 4.1]{Beal}, $L(t)=\dd t/t$ is additive under products with compatible brackets. Fix $\xi$ at the place. For $t\ne0$ the two systems of roots differ by a compatible system of $p$-power roots of unity. Its Teichm\"uller lift is a unit evaluating to one, hence belongs to $1+\xi A_{\rm inf}$. This changes $L$ by an integral element. In particular any lower bound $d\le v(t)$ on $v(\dd t)$ is intrinsic. Compatible choices may therefore be made separately for each identity. For nonintegral $t$ only the logarithmic rule is needed, extended by taking quotients. For polynomial relations on integral arguments with $\Z_p$ coefficients, ordinary differentiation is valid modulo integral error. This follows by subtracting the bracket evaluations from the lifted relation and dividing by $\xi$, since the bracket error belongs to $\ker\theta=\xi A_{\rm inf}$. Quotients by units are therefore allowed. Unramified integral elements have integral first coefficient by a separable polynomial relation.

We use $v(L(t))\ge-1$ in a tame field. To see this, after an unramified enlargement write a uniformizer as $\pi_0=p^{1/f}$ with $p\nmid f$. Then $v(L(\pi_0))\ge-1$ by the product rule and $v(\dd p)\ge0$. Expanding a unit in the integral power basis gives the same bound on its logarithmic coefficient. Factoring off the uniformizer proves the assertion, and yields $v(\dd t)\ge v(t)-1$ for integral nonzero $t$. At two we will also use $v(\dd i)\ge-1$ from $i^2=-1$. In fact the first coefficient of any $u\in\Z_2[i]$ has valuation at least $-1$, by writing $u=u_0+iu_1$ with $u_j\in\Z_2$. If $t\in\Q_2(i)$ has integer valuation $k\ge0$, then $t=2^ku$ with $u$ a unit. Hence $v(L(t))\ge-1$ in this situation.

\begin{lemma}\label{rates}
At zero weight with $d\le0$, the gain is $d/2$. Suppose instead that $c=m$ and $d=3m/4$, with $m>0$. At heights $S_0=0$ and $S_1=(\log2)/2$ one can obtain gains $m g_0,m g_1$, respectively, with
\[
 w_j=\tfrac{\sqrt5}4e^{-S_j/2},\qquad
 g_j=\tfrac32(w_j-1/3),\qquad
 \frac{g_0+g_1}{4}>\rho:=0.1359.
\]
For $c=m$, $d=4m/5$ the corresponding mean rate exceeds $\eta=0.1405$.
\end{lemma}
\begin{proof}
Use weight $mw_j$ in \eqref{gain}. After dividing by $m$, the breakpoints are $z_1=3/(4w_j)$ and $z_2=5/(4w_j)$, both in $[1,3]$. Integrating the three pieces gives
\[
 \tfrac34\{w_j(\log(z_1z_2/3)-S_j)+2w_j-2/3\}.
\]
Since $z_1z_2=3e^{S_j}$, this is $g_j$. The final comparison follows from $\sqrt5>2.23606$ and $2^{-1/4}>0.84089$. The zero-weight claim follows by integration of a constant.

For the second rate, used in Section~\ref{finite}, take $d=4m/5$. The same calculation with $z_1=(4/5)/w$ and $z_2=(6/5)/w$ gives $w=\sqrt{8/25}\,e^{-S_j/2}$ with $1<z_1<z_2<3$. The analogue of $(g_0+g_1)/4$ is
\[
 \frac{\sqrt{72/25}(1+2^{-1/4})-2}{8}>\eta:=0.1405.
\]
\end{proof}

\clearpage
\section{An eight-point fibre}\label{cover}
Call an integer $4$-full when each of its prime exponents is at least four, allowing $1$. The power of two in $y$ is unrestricted. For every $y$, let $R_y$ be the product of the distinct odd primes occurring in $y$ with exponent at least five, with empty product one.
\begin{proposition}\label{bound}
Let $x>1$ be powerful, $y>0$, $|x-y|=1$, and the odd part of $y$ be $4$-full. Under Input~\ref{sp}, with $a=v_2(y)$,
\[
 y<\begin{cases}
   2^{70} & a=0,\\
   2^{100} & a=1,\\
   2^{40} & a\ge2\text{ even},\\
   2^{80} & a\ge3\text{ odd}.
 \end{cases}
\]
If $a=1$, the stronger bound $yR_y^2<2^{100}$ holds.
\end{proposition}
\begin{proof}
We may assume $y\ge2^{40}$. Choose $Y=y$ if $x=y-1$, and $Y=-y$ if $x=y+1$. Thus $|1-Y|=x$ and $|Y|=y$. Put $H=\log y$ and consider all eight roots $U$ and their associated points
\begin{equation}\label{covereq}
  4U^4(1-U^4)=Y,\qquad (1-2U^4)^2=1-Y,\qquad
  P_U=[1+U:i(1-U)] .
\end{equation}
They are distinct, since $Y\notin\{0,1\}$. Write $T=U^4$. For both roots $T=(1\pm\sqrt{1-Y})/2$,
\[
  1<\tfrac12(\sqrt{y-1}-1)\le |T|\le\tfrac12(1+\sqrt{y+1})
  <\tfrac{\sqrt y}{2}(1+2y^{-1/2}).
\]
The imaginary part of $i(1-U)/(1+U)$ is $(1-|U|^2)/|1+U|^2\ne0$. Thus every point is nonrational.

Take a finite Galois extension of $\Q$ containing all eight roots and $i$. At every embedding the norm of the displayed row for $P_U$ is $\sqrt{2(1+|U|^2)}$. We use the following notation throughout the proof.
\begin{center}
\small
\renewcommand{\arraystretch}{1.15}
\setlength{\tabcolsep}{4pt}
\begin{tabular*}{\linewidth}{@{}l@{\extracolsep{\fill}}ll@{}}
\toprule
\textbf{Symbol} & \textbf{Definition} & \textbf{Role} \\
\midrule
$a,\ H$ & $v_2(y),\ \log y$ & $2$-adic order and log size of $y$ \\
$R_y$ & $\prod_{p\text{ odd},\,v_p(y)\ge5}p$ & Each such prime contributes once \\
$n_v$ & $[E_v:\Q_p]/[E:\Q]$ & Local weight, $\sum_{v\mid p}n_v=1$ \\
$G_v(U)$ & $G(c_v,d_v,w_v,S_v)$ & Local gain for $P_U$ in \eqref{gain} \\
$D_v(U)$ & $\min\{v(1+U),v(1-U)\}$ & Finite height correction \\
$\avg_U F(U)$ & $\tfrac18\sum_{4U^4(1-U^4)=Y} F(U)$ & Mean over eight roots at fixed $v$ \\
$E_y$ & $\tfrac12\log\!\big(\sqrt{1+2y^{-1/2}}+\sqrt2\,y^{-1/4}\big)$ & Archimedean error in \eqref{fibre} \\
\bottomrule
\end{tabular*}
\end{center}
Moving the finite contribution to the left in \eqref{spectral} and averaging gives
\begin{equation}\label{fibre}
 \sum_{p,v\mid p} n_v\avg_U (G_v(U)+D_v(U))\log p
 \le \frac H8+\frac{\log2}4+E_y+\Phi .
\end{equation}
The error $E_y$ is bounded above by $(y^{-1/2}+\tfrac32y^{-1/4})/2$. Thus $E_y<0.0011\log2$ for $y\ge2^{40}$ and $E_y<0.0001\log2$ for $y\ge2^{70}$. The transformation in \eqref{covereq} has determinant $-2i$. At any odd prime its matrix is integral and invertible, $U$ is integral, and $D_v(U)=0$.

\subsection*{Odd primes}
Fix $v\mid p$ with $p$ odd. All local extensions needed for \eqref{covereq} are tame, since they are obtained by adjoining square roots and roots of unity of order dividing four. The four points corresponding to $U=1,-1,i,-i$ are
\[
 [1:0],\quad [0:1],\quad [1:1],\quad [1:-1].
\]
The first two have height $S_0$ and the other two have height $S_1$. If $s=i(1-U)/(1+U)$, respective local coordinates are $s,1/s,s-1,s+1$. They come from the integral bases with first row $(1,0),(0,1),(1,1),(1,-1)$ and second row $(0,1),(1,0),(0,1),(0,1)$, respectively.

If $m=v_p(y)>0$, then $m\ge4$. The equation $T(1-T)=Y/4$ has a root of valuation $m$ and a root at depth $m$ from one, by simple-root lifting. Over the first root the four $U$ have valuation $m/4\ge1$. An integral chart of $P_U$ has integral first coefficient by the tame bound on $U$ and the unit denominator. We use zero weight. Over the second root there is one $U$ with $v(U-\lambda)=m$ for each $\lambda\in\{1,-1,i,-i\}$. The transverse coordinate in a unimodular basis starting with the corresponding primitive target row has valuation $m$. This follows by taking the determinant with that row, since the transformation has unit determinant locally and the target row is primitive. Its first coefficient has valuation at least $m-1\ge 3m/4$. Lemma~\ref{rates} therefore gives a mean gain of at least $\rho m$.

If $p\mid x$, then $v(1-2T)=v_p(x)/2\ge1$. Thus $T$ is a unit with integral first coefficient, by the tame bound applied to $1-2T$. Differentiating $U^4=T$ modulo integral error shows that $U$ also has integral first coefficient. If $p\nmid xy$, all roots are unramified by simple-root lifting. In both cases an integral chart with unit denominator and weight zero suffices. This proves that the odd primes contribute at least
\begin{equation}\label{odd}
 \rho(H-a\log2)+5(\eta-\rho)\log R_y.
\end{equation}

Here we used $m-1\ge4m/5$ for each $m\ge5$, and the second rate in Lemma~\ref{rates}.

\subsection*{Places above two}
We give bounds at each $v\mid2$. In the chart $s=i(1-U)/(1+U)$, if $s,U$ are integral we have
\begin{equation}\label{diff}
 (1+U)\dd s\equiv (1-U)\dd i-(s+i)\dd U \pmod {\mathcal O_{\mathbb C_2}},
 \qquad s+i=\frac{2i}{1+U}.
\end{equation}
In particular, for a unit denominator and integral $U$ we can use $v(\dd s)\ge\min\{-1,1+v(\dd U)\}$. For $V=1/U$ with $v(V)>0$ the same bound holds with $V$ in place of $U$, by negating the chart function.

\smallskip\noindent\textit{Case $a=0$.}
Now $b=v_2(x)\ge2$. Write $R=1-2T$, so $R^2=1-Y$ and $v(R)=b/2$. The logarithmic coefficient of $1-Y\in\Q_2^\times$ has valuation at least $-1$, giving $v(\dd R)\ge b/2-2\ge-1$. Thus $1-R$ is a unit with first coefficient of valuation at least $-1$. With $V=1/U$,
\[
 V^4=2/(1-R),\quad v(V)=1/4,\quad v(L(V^4))\ge-1.
\]
Hence $v(\dd V)\ge-11/4$, $v(\dd s)\ge-7/4$, $D_v=-1/4$ and $G_v+D_v\ge-9/8$.

\smallskip\noindent\textit{Case $a=1$.}
All roots have $v(U)=-1/8$, by $T(1-T)=Y/4$. Thus $D_v(U)=-1/8$. With $V=1/U$ and $b=4/Y\in2\Z_2$ of valuation one,
\[
 V^8-bV^4+b=0,\qquad v(8V^7-4bV^3)=27/8.
\]
Indeed the two terms have valuations $31/8$ and $27/8$. The integral polynomial rule gives $v(\dd V)\ge-27/8$, so $v(\dd s)\ge-19/8$. At weight zero this yields
\begin{equation}\label{aone}
 \avg_U(G_v+D_v)\ge-19/16-1/8=-21/16.
\end{equation}

\smallskip\noindent\textit{Case $a=2$.}
The polynomial $T^2-T+Y/4$ reduces to $T^2+T+1$, so $T$ is an unramified unit and $1+U$ is a unit. Since $4L(U)=L(T)$ for compatible brackets, $v(\dd U)\ge-2$. Equation~\eqref{diff} gives $v(\dd s)\ge-1$, and the mean is at least $-1/2$.

\smallskip\noindent\textit{Case $a\ge3$.}
The two roots $T$ belong to $\Q_2$ by simple-root lifting. One has valuation $a-2$ and the other is at depth $a-2$ from one. Each accounts for half of the fibre.

On the first half $D_v=0$ and $v(\dd U)\ge(a-2)/4-3$, since $4L(U)=L(T)$ and $v(L(T))\ge-1$. If $a$ is even, $T=2^{a-2}u$ with $u\in\Z_2^\times$, so $(a-2)L(2)+L(u)$ is integral. In this case $v(\dd U)\ge(a-2)/4-2$. The unit denominator in \eqref{diff} gives
\[
 G_v+D_v\ge
 \begin{cases}
 -7/8&a=3,\\
 -5/8&a=5,\\
 -1/2&a=4\text{ or }a\ge6 .
 \end{cases}
\]

On the second half first take $a=3$ or $4$. The four valuations $v(U-\lambda)$ for $\lambda^4=1$ sum to $a-2$ and each equals $(a-2)/4$. Indeed the pairwise distances of the fourth roots of unity have valuations at least $1/2$. If any of the four valuations were below $1/2$ they would all agree. Otherwise their sum is at least two, with equality forcing all to be $1/2$.

When $a=3$, $v(\dd U)\ge-2$ since $T$ is a rational $2$-adic unit. Here $D_v=1/4$, $v(s+i)=3/4$. In \eqref{diff} the two terms on the right have valuations at least $-3/4,-5/4$. Accounting also for the integral error and dividing by $1+U$ gives $v(\dd s)\ge-3/2$ and $G_v+D_v\ge-1/2$.

When $a=4$ or $5$, solve $b^2+b=(T-1)/4$ in the unramified quadratic extension by lifting a root in $\mathbb F_4$ (the right side reduces to $1$ or $0$). Then $U^2=\pm(1+2b)$ is an unramified unit, so $v(\dd U)\ge-1$. Put $\delta=v(1-U)=v(1+U)$. For $a=4$ we have $\delta=1/2$. For $a=5$ choose $b\in2\Z_2$, which has valuation one. Then $v(1-U^2)$ equals two or one according to the sign. The two summands $v(1-U),v(1+U)$ agree because a smaller valuation below one forces equality and otherwise their sum is at least two. Thus $\delta=1$ or $1/2$. In both cases $v(s+i)=1-\delta$ and \eqref{diff} gives
\[
 v(\dd s)\ge\min(\delta-1,-\delta,0)-\delta=-2\delta.
\]
Hence $G_v+D_v\ge0$ on this half.

For the second root when $a\ge6$, write $T=r^4$ with $r\in1+4\Z_2$ and $v(r-1)=a-4$. In fact, setting $r=1+4z$ gives
\[
 z+6z^2+16z^3+16z^4=(T-1)/16 .
\]
The left side reduces to $z$ with unit derivative, and has the valuation of $z$. For $U=\pm r$ use the short target at $U=\pm1$, reversing the chart at $-r$. The transverse coordinate is $\pm i$ times a rational $2$-adic number of valuation $a-5$, so its first coefficient has valuation at least $a-6$. Here $D_v=1$. For $U=\pm ir$ use the target at $\pm i$. In this case $D_v=1/2$ since $v(1\pm i)=1/2$. Subtracting the target value from $s$ gives a transverse coordinate of valuation
\[
 1+v(r-1)-1/2-1/2=a-4
\]
by the determinant formula. This coordinate belongs to $\Q_2(i)$ and has integer valuation, so its first coefficient has valuation at least $a-5$. Consequently on all four of these points we may take $c=a-6$, $d=3c/4$. Lemma~\ref{rates} (zero weight for $a=6$) and the corrections on the two halves give
\begin{equation}\label{ahigh}
 \avg_U(G_v+D_v)\ge\rho(a-6)+3/8-1/4=\rho(a-6)+1/8.
\end{equation}

\subsection*{Combining the estimates}
For clarity the losses in units of $\log 2$ are as follows. All decimal entries are exact rationals.
\begin{center}
\begin{tabular}{ccc}
\toprule
$a$ & Lower bound for $\avg_U(G_v+D_v)$ & Upper bound for $\rho a-\avg_U(G_v+D_v)$\\
\midrule
$0$ & $-9/8$ & $1.1250$\\
$1$ & $-21/16$ & $1.4484$\\
$2$ & $-1/2$ & $0.7718$\\
$3$ & $-11/16$ & $1.0952$\\
$4$ & $-1/4$ & $0.7936$\\
$5$ & $-5/16$ & $0.9920$\\
$\ge6$ & $\rho(a-6)+1/8$ & $0.6904$\\
\bottomrule
\end{tabular}
\end{center}
Write $L_a$ for the last column. Since $\sum_{v\mid p}n_v=1$, equations \eqref{fibre} and \eqref{odd} imply
\[
  0.0109\log_2 y+0.023\log_2 R_y
  < L_a+0.25+E_y/\log2-0.426/\log 2.
\]
For positive even $a$ the right side is at most $0.7936+0.2511-0.426/0.694<40\cdot0.0109$. In all other cases we may use $y\ge 2^{70}$ and replace $0.2511$ by $0.2501$. This gives the stated bounds. For the weighted bound use $0.023>2\cdot0.0109$ when $y\ge2^{70}$. Below that threshold $R_y^5\le y$ gives $yR_y^2\le y^{7/5}<2^{98}$.
\end{proof}

\section{The finite classification}\label{finite}
\begin{lemma}\label{finitelemma}
Within the explicit ranges of Proposition~\ref{bound}, the only pairs satisfying the hypotheses of Theorem~\ref{adj} are $(9,8)$ and $(57121,57122)$. This assertion is independent of Input~\ref{sp}.
\end{lemma}
\begin{proof}
We use boxes slightly larger than necessary, retaining $y<2^{80}$ for all $a\ge2$.
First take $a=1$ or positive even and the odd part of $y$ a square $t^2$. Each odd powerful integer $t$ has a unique representation $t=h^2b^3$ with $h,b$ odd and $b$ squarefree. Indeed one assigns a factor of $b$ precisely at the odd exponents, all of which are at least three. Thus for the bound $2^D$ we enumerate
\begin{equation}\label{enum}
 y=2^a h^4 b^6<2^D,\qquad x\in\{y-1,y+1\},\qquad x>1.
\end{equation}
For each $a$ take all odd squarefree $b$ with $b^6<2^{D-a}$, then all positive odd $h$ with $h^4 b^6<2^{D-a}$. In particular $b=1$ and $h=1$ are included. Both odd neighbours lie below $2^D$ because $y$ is even.

Strip the prime factors of $x$ up to $2^{D/5}$, rejecting the input whenever an exponent is exactly one. The remaining integer has at most four prime factors counted with multiplicity, since five primes strictly above the cutoff have product greater than $2^D$. Its allowable exponent partitions are the empty one, $(2),(3),(4),(2,2)$. It suffices to test whether the remainder is a square or a cube, including one. The computation uses only integer operations.

\begin{center}
\begin{tabular}{lrrr}
\toprule
Range & Values of $y$ & Neighbours $x>1$ & Powerful $x$\\
\midrule
$a=1$, $y<2^{80}$ & 704\,489 & 1\,408\,977 & 1\\
$a=1$, $2^{80}\le y<2^{100}$ & 21\,913\,033 & 43\,826\,066 & 0\\
$a$ even, $y<2^{80}$ & 2\,017\,679 & 4\,035\,358 & 0\\
\midrule
Total & 24\,635\,201 & 49\,270\,401 & 1\\
\bottomrule
\end{tabular}
\end{center}
The hit occurs at $a=1$, $b=1$, $h=13$, $x=y-1=239^2$. For the first and third rows the trial cutoff is $2^{16}$. For the second it is $2^{20}$. The one missing neighbour in the first row is $x=1$ at $y=2$.

The programs \texttt{enumerate.cpp} and \texttt{extended.cpp} implement \eqref{enum}. The latter accelerates trial division by an odd prime $p$. Put $j=xp^{-1}\bmod 2^{128}$ in the least nonnegative residues. Then $p\mid x$ exactly when $j\le\lfloor(2^{128}-1)/p\rfloor$, because in this range $jp$ and $x$ are congruent integers in the same interval of length $2^{128}$. The inverse is checked directly. All modular wraparound uses unsigned arithmetic. The first failed odd $h$ is at most three times the preceding one, so even the failing product is below $81\cdot2^{100}$. Even the first failing $b$ is below $2^{17}$, so $2b^6<2^{103}$. For variable $a$ the code compares $b^6$ with a shifted bound before multiplying by $2^a$. The binary root tests use powers bounded by $2^{102}$.

The second implementation, \texttt{independent.cpp}, generates $t$ recursively by adjoining primes in increasing order, with every exponent at least two. The bound $t\le2^{50}$ suffices, so its prime sieve through $2^{25}$ includes every possible base. It uses ordinary division, an adaptive cutoff and integer Newton iteration. If untested primes exceed or equal $B$ and the remainder is below $B^5$, the same partition argument applies. From an integer upper bound for a $k$th root, the floored Newton step stays at least the floor of the root by the arithmetic--geometric mean inequality and decreases strictly above it. The two implementations give the same totals and the same pair. 
\smallskip\noindent\emph{Extension to all exponents.}
Every $4$-full odd integer has a unique expression $h^4 b^5 c^6 d^7$ with $h,b,c,d$ odd and $b,c,d$ squarefree and pairwise coprime. Choose $b,c,d$ at primes where the exponent is $1,2,3$ modulo four, respectively, and put the remaining fourth power into $h^4$. No coprimality constraint is imposed on $h$. For positive $a$ the first search through the additional values of $y$ skips exactly the previous case, namely $b=d=1$ with $a=1$ or $a$ even. For $a=0$ each even neighbour is tested after checking divisibility by four and removing its entire power of two. At $y=1$ the only positive neighbour is $2$, which is rejected. The results are
\begin{center}
\begin{tabular}{lrrr}
\toprule
Additional range & Full count & Second check & Hits\\
\midrule
$a=0$, $y<2^{70}$ &385\,641&385\,641&0\\
$a=1$, $y<2^{100}$ &40\,511\,655&7\,705\,078&0\\
$a\ge2$, $y<2^{80}$ &7\,757\,333&7\,757\,333&1\\
\bottomrule
\end{tabular}
\end{center}
The ordinary boxes together contain $73\,289\,830$ values of $y$. The additional hit is $a=3$, $y=8$, $x=9$. For $a=0$ the two methods are ordered prime-power recursion and the displayed decomposition. In this case $x$ might equal $2^{70}$, which causes no problem since the entire power of two is removed before trial division. For positive $a$ the second method recursively assigns primes of exponents at least five and fills in a coprime squarefree fourth power from the remaining primes. It uses the sharper bound $yR_y^2<2^{100}$ at $a=1$, charging two extra exponents upon introduction of each prime of order at least five. Thus both methods cover the entire required region. The unweighted first computation alone certifies the larger boxes in the table. The weighted computation independently certifies the classification in the region required by Proposition~\ref{bound}.

The same trial-division and square-or-cube test applies throughout. The prime sieve through $2^{25}$ in the second search includes all possible fourth-power bases. At every guarded multiplication by such a prime the previous value is below $2^{100}$, so even the overshoot is below $2^{125}$. The first search bounds $b,c,d$ by $2^{20}$ and checks the running product after each multiplication. The fourth-power loop obeys the same overshoot bound as before. The supplementary material includes all sources, search logs and independent integer counts.
\end{proof}
\nopagebreak[3]
\begin{proof}[Proof of Theorem~\ref{adj}]\begin{samepage}
Apply Proposition~\ref{bound} and Lemma~\ref{finitelemma}. Both listed pairs work because $9=3^2$, $8=2^3$ and $239^2+1=2\cdot13^4$.\end{samepage}
\end{proof}

\subsection*{A consequence for a centre of order one at two}
\begin{proposition}\label{center}
Under Input~\ref{sp}, the only solution to $|2X^2-y|=1$ in positive integers with $X>1$ and $y$ $4$-full is
\[
 (X,y)=(11,243).
\]
\end{proposition}
\begin{proof}
If $X$ is even then $2X^2$ is powerful, and Theorem~\ref{adj} excludes an odd $y$. Suppose $X$ is odd. Set $x=2X^2$. The archimedean estimate and all calculations at odd primes in Proposition~\ref{bound} apply because the odd part of $x$ is powerful. In the case $a=0$ we now have $b=1$. With $R=1-2T$, $V=1/U$, the identities $R^2=1-Y$ and $V^4=2/(1-R)$ give
\[
 v(R)=1/2,\quad v(\dd R)\ge-3/2,\quad
 v(L(V^4))\ge-3/2,\quad v(\dd V)\ge-13/4.
\]
Indeed $1-R$ is a unit, and differentiation modulo integral error gives $v(\dd(1-R))\ge-3/2$. The chart with parameter $V$ gives $v(\dd s)\ge-9/4$. At weight zero we obtain $G_v+D_v\ge-9/8-1/4=-11/8$. Thus for $y\ge2^{70}$,
\[
 0.0109\log_2 y < 11/8+0.2501-0.426/0.694 <93\cdot0.0109 .
\]
We test the $22\,103\,897$ odd $4$-full integers $y<2^{93}$ by the two enumerations just described. The program \texttt{center.cpp} adjoins prime powers with increasing bases and checks squares by bisection. The independent program \texttt{center\_verify.py} uses $h^4b^5c^6d^7$ and integer square roots. For odd $X$ the only possible numerator among $y\pm1$ must be $2\bmod16$. Both checks yield only $243=3^5=2\cdot11^2+1$ for $X>1$.
\end{proof}

\begin{corollary}
Assume Input~\ref{sp}. If $\tau(m-1)=\tau(m)=\tau(m+1)=2K$, with $K>1$ and $(K,6)=1$, and $v_2(m)=1$, each odd neighbour has a prime factor of exponent exactly one.
\end{corollary}
\begin{proof}
Write $m=2X^2$ with $X>1$ powerful. An odd neighbour with no prime of exponent one is $4$-full by the exponent restrictions of Section~\ref{reduction}. Proposition~\ref{center} forces $X=11$, which is not powerful.
\end{proof}

\clearpage
\section{Infinite families by elementary arguments}\label{elem}
This section gives proofs independent of the spectral estimate and the finite classification. In particular the families include parameters with repeated prime factors. Write $\Omega$ for the number of prime factors counted with multiplicity, and $\omega$ for the number of distinct prime factors. We need the following special case of the primitive divisor argument.
\begin{lemma}\label{orders}
Let $l$ be an odd prime, $j\ge1$ and $z\ge3$. Each of $z^{l^j}-1$ and $z^{l^j}+1$ has at least $j$ distinct odd prime factors. If $z$ is even, each has at least $j+1$.
\end{lemma}
\begin{proof}
For each $1\le i\le j$ put $V=z^{l^{i-1}}$. For either fixed sign the integer $(V^l\pm1)/(V\pm1)$ is odd and greater than $l$. If $l$ divides this quotient, reduction modulo $l$ forces $l\mid V\pm1$, and binomial expansion shows that the quotient has $l$-adic order one. Thus it has an odd prime divisor $r\ne l$. Such a divisor cannot divide $V\pm1$, since then the quotient would be $l$ modulo $r$. The order of $z$ modulo $r$ is $l^i$ for the minus sign and $2l^i$ for the plus sign. These orders distinguish all the primes. For even $z\ge4$ an odd divisor of $z\pm1$ supplies one more prime.
\end{proof}

\begin{theorem}\label{family}
Let $(K,6)=1$ and $s=\Omega(K)\ge3$. Suppose that for each divisor $f>1$ of $K$ there is an odd prime $l$, allowed to depend on $f$, such that
\begin{equation}\label{crt}
 l^s\mid f-3,\qquad l^s\mid r-1\quad\text{for every prime }r\mid K/f.
\end{equation}
Then no even $N$ satisfies $\tau(N)=\tau(N+2)=2K$.
\end{theorem}
\begin{proof}
Apply \eqref{pair}--\eqref{budget}, and set $f=e+1$. We have $\omega(x)\le s$ and $\omega(AB)\le\Omega(2K/f)\le s$. Every even exponent in $AB$ is divisible by $l^s$, since that exponent plus one divides $K/f$. If $A$ is square, $A=1$ would give $x=1$ or $3$, impossible. Otherwise $A=z^{l^s}$ with $z\ge3$. All odd prime factors of $A+\varepsilon$ divide $B$, so Lemma~\ref{orders} gives $\omega(B)\ge s$ while $A>1$. If $B$ is square, $2^{e-2}B=z^{l^s}$ with $z$ even and at least four, since $e-2=f-3$ is positive and even. This includes $B=1$. Now $x=z^{l^s}-\varepsilon$ has at least $s+1$ distinct odd prime factors. Both cases give contradictions.
\end{proof}

For each fixed $s\ge3$ choose distinct primes $l_1,\ldots,l_s\ge5$. Choose distinct primes $p_i>5$ with
\[
 p_i\equiv3\pmod4,\qquad
 p_i\equiv3\pmod{l_i^s},\qquad
 p_i\equiv1\pmod{l_j^s}\quad(j\ne i).
\]
For $K=\prod_i p_i$ and $p_i\mid f$, take $l=l_i$. These progressions give infinitely many examples by Dirichlet's theorem. To have $\gcd_i(p_i-1)=2$, fix the first $s-1$ primes and impose $p_s\equiv2\pmod r$ at each odd prime $r$ dividing all their predecessors and outside the prescribed moduli. No $l_i$ divides all $p_j-1$, because $p_i-1\equiv 2\bmod l_i$. The added congruences are compatible and the resulting progression is reduced.

\clearpage
\subsection*{A repeated prime}
The preceding construction assigns a different modulus to each prime factor. A repeated prime needs a separate argument.
\begin{theorem}\label{repeat}
Let $p,q>100$ be primes satisfying the following progressions. A dash denotes an unrestricted residue.
\[
\begin{array}{c|rrrrrrr}
 \text{modulus}&72&11&125&58&343&19^3&66\\ \hline
 p&1&1&3&13&1&5&-\\
 q&11&-&1&1&3&-&29
\end{array}
\]
Then no even $N$ satisfies $\tau(N)=\tau(N+2)=2p^2q$. There are infinitely many such pairs with $\gcd(p-1,q-1)=2$ in each ordering of $p,q$.
\end{theorem}
\begin{proof}
The progressions are consistent. They reduce to $p\equiv444121429753$ modulo $6754420827000$ and $q\equiv292008251$ modulo $984753000$. The common prescribed odd prime moduli $3,5,7,11,29$ never force both predecessors to vanish. For $p<q$ fix $p$ first, then require $q\equiv2$ at the odd prime divisors of $p-1$ outside the modulus for $q$. For $q<p$ fix $q$ first, imposing also $q\equiv2\pmod {19}$, and proceed in the same way for $p$. The two progressions prescribe $p\equiv1$, $q\equiv3\pmod4$. Dirichlet's theorem proves the infinitude. For example $p=13952963083753$, $q=6200526251$ satisfy all the displayed conditions and the gcd condition.

Put $f=e+1$. If $q\mid f$, the argument for \eqref{crt} applies at this particular $f$ with $l=7$, since $q\equiv3$ and $p\equiv1$ modulo $7^3$. Thus $f=p$ or $p^2$.

\smallskip\noindent\textit{When $A$ is square.}
By \eqref{AB} and reduction modulo eight, $\varepsilon=-1$. The case $A=1$ is impossible. If $\tau(A)=p$ or $q$, then $A$ is a $7^3$-th or a $5^3$-th power, respectively, and $A-1$ has at least three odd prime divisors. This contradicts $\omega(AB)\le3$. The only remaining possibility is $f=p$, $\tau(A)=pq$ and $B$ prime. Write $A=z^2$. Then
\[
 (z-1)(z+1)=2^{p-4}B.
\]
One factor is a power of two. Since $z>3$ and one factor has $2$-adic order one, the power of two must be $2^{p-5}$. Now $z=2^{p-5}\pm1$ has at least three odd prime factors by Lemma~\ref{orders} with base $2^{(p-5)/19^3}$ (the exponent is a positive even integer), contradicting $\omega(z)\le2$.

\smallskip\noindent\textit{When $B$ is square.}
Set $W=2^{(f-3)/2}\sqrt B$. We have $8\mid W$, $\omega(B)\le2$ and $x=W^2-\varepsilon$. If $\varepsilon=1$, then $W-1,W+1$ are coprime odd integers greater than one. For one of them, say $F$, the value $\tau(F^2)$ is $p$ or $p^2$, as only one factor can use $q$. Therefore $F$ is a $36$th power, since $72\mid p-1$. Modulo eight this forces $F=W+1$. Each of $3,7,13,19,37$ divides either $F$ or $W$, since each predecessor divides $36$. This is impossible because $\omega(F)\le2$ and $W$ has at most two odd prime factors.

We are left with
\begin{equation}\label{last}
 x=W^2+1,\qquad A=2^{f-4}B+1,\qquad 3\mid AB .
\end{equation}
The last assertion follows from $3\nmid x$ and \eqref{pair}. We list the possibilities for $\tau(B)\mid p^2q/f$.

\begin{itemize}
\item If $f=p$ and $\tau(B)$ is $1$ or $q$, then $x$ is one more than a $5^3$-th power of an even integer at least four, by $5^3\mid p-3,q-1$. Lemma~\ref{orders} contradicts $\omega(x)\le3$.
\item If $f=p^2$ and $B=1$, write $x=4^{(p^2-3)/2}+1$. The exponent is odd and prime to five, so $v_5(x)=1$ by expanding $4=-1+5$. This is impossible.
\item If $f=p$ and $\tau(B)=p$, write $B=t^{p-1}$ with $t$ prime. For $t\ne3$, reduction modulo $27$ gives $A\equiv 1+1/8\pmod {27}$ since $18\mid p-1$. Thus $v_3(A)=2$, impossible. For $t=3$ we obtain $x=6^{p-1}/4+1$. All primes dividing $W^2+1$ are $1\bmod4$ since $W$ is even. As $p^2\mid\tau(x^2)$, either one exponent of $x$ is at least $(p^2-1)/2$, or two distinct primes occur in $x$ with exponents at least $(p-1)/2$. Hence
\[
 x\ge\min\{5^{(p^2-1)/2},65^{(p-1)/2}\}>6^{p-1},
\]
a contradiction.
\item The remaining pairs $(f,\tau(B))$ are $(p^2,q)$ and $(p,pq)$. In both cases $A$ is prime, greater than $73$, so $3\mid B$. Thus $B$ has one of the four forms
\[
 3^{q-1},\quad 3^{pq-1},\quad 3^{q-1}t^{p-1},\quad 3^{p-1}t^{q-1},
\]
with $t\ne3$ prime where present. For the first three forms choose $l\in\{67,73\}$ different from $t$ if present. Since $l-1\mid p-1$, we have $8A\equiv8+3^{q-1}\equiv0\pmod l$, using $3^{28}\equiv-8\pmod{67}$ and $3^{10}\equiv-8\pmod{73}$. For the last form $f=p$. Choose $l\in\{11,59\}$ different from $t$. Here $l-1\mid q-1$, and $8A\equiv8+6^{p-1}\equiv0\pmod l$, by $6^2\equiv-8\pmod{11}$ and $6^{12}\equiv-8\pmod{59}$. Both conclusions contradict the primality of $A$. \qedhere
\end{itemize}
\end{proof}

\paragraph{What remains open.}
Even with the spectral input, the existence of three consecutive integers for every admissible divisor count remains a separate problem. The elementary reduction in Section~\ref{reduction}, the finite tests of Section~\ref{finite} and the results in Section~\ref{elem} are independent of that input. The missing general step in such a proof is a range exclusion for the powerful neighbours in Theorem~\ref{adj}.

\paragraph{AI assistance.}
OpenAI ChatGPT and Codex were used in the mathematical development, literature search, proof review, programming and writing of this manuscript. The computations concern the finite ranges and constants stated here. They do not check the proof of the spectral height inequality.

\end{document}